\documentclass[letterpaper,11pt, margin=1in, reqno]{amsart}
\usepackage[utf8]{inputenc}
\usepackage{amsmath, amssymb}
\usepackage[english]{babel}
\usepackage{amsthm}
\usepackage{dsfont}
\usepackage{mathrsfs}
\usepackage{geometry}
\usepackage{array}
\usepackage{tikz-cd}
\usepackage{verbatim}
\usepackage{graphicx}
\usepackage{mathtools}
\usepackage{hyperref}
\usepackage{upgreek}
\usepackage{import}
\usepackage{physics}
\usepackage{tikz}
\usepackage{mathdots}
\usepackage{yhmath}
\usepackage{cancel}
\usepackage[dvipsnames]{xcolor}
\usepackage{siunitx}
\usepackage{multirow}
\usepackage{extarrows}
\usepackage{booktabs}
\usetikzlibrary{fadings}
\usetikzlibrary{patterns}
\usetikzlibrary{shadows.blur}
\usetikzlibrary{shapes}
\usepackage[backend=bibtex,style=alphabetic,sorting=nyt]{biblatex}
\newtheorem{theorem}{Theorem}[section]
\newtheorem{proposition}{Proposition}[section]
\newtheorem{corollary}{Corollary}[theorem]
\newtheorem{lemma}[theorem]{Lemma}
\theoremstyle{definition}
\newtheorem{definition}{Definition}[section]
\theoremstyle{remark}
\newtheorem*{remark}{Remark}

\DeclareMathOperator{\Ima}{Im}

\DeclareMathOperator{\diam}{diam}
\DeclareMathOperator{\dist}{dist}
\DeclareMathOperator{\spt}{spt}

\DeclareMathOperator{\Lip}{Lip}

\newcommand{\hm}{\mathcal{H}}
\newcommand{\hc}{\mathcal{H}_\infty}
\newcommand{\e}{\epsilon}

\newcommand{\restr}{\mathbin{\llcorner}}

\newcommand{\RR}{\mathbb{R}}

\newcommand{\ZZ}{\mathbb{Z}}

\newcommand{\DD}{\mathbb{D}}

\newcommand{\betasqSetCenterRadius}[3]{\beta_{2,#1}^d(#2,#3)^2}
\newcommand{\cbetasqSetCenterRadius}[3]{\check{\beta}_{2,#1}^d(#2,#3)^2}

\title{Quantifying Unrectifiability Using Jones' Square Function}
\author{Amad Khan}
\address{Department of Mathematics\\ Stony Brook University\\ Stony Brook, NY 11794-3651}
\email{amad.khan@stonybrook.edu}

\thanks{The author was partially supported by the NSF grant DMS-2154613.}

\begin{document}
	\maketitle
	\begin{abstract}
		In this paper we quantify unrectifiability for sets and measures. 
		We consider sets with uniform lower bounds on the Jones square function, and for these sets we obtain a lower bound for the Lipschitz constant for bi-Lipschitz surfaces which approximate them. 
		For measures, we consider uniform lower bounds on a square function in terms of Tolsa's $\alpha$-numbers, and obtain a lower bound for the Carleson constant for uniformly rectifiable measures which approximate them in a variant of the $1$-Wasserstein metric. 
	\end{abstract}
	
	\section{Introduction}	
	
	For $\hm^d$-measurable subsets of finite measure in $\RR^n$, a characterization of $d$-rectifiability (and hence for $d$-unrectifiability) can be given in terms of the Jones square function. In \cite{Tol15} and \cite{AT15}, Tolsa and Azzam-Tolsa prove that a finite measure set $E$ is $d$-rectifiable if and only if 
	\[\int_0^1\beta_{2,E}^d(x,t)^2\frac{dt}{t} < \infty,\]
	for a.e. $x\in E$. Here, the $L^2$-Jones $\beta$-numbers, $\beta_{2,E}^d(x,t)$, are defined as
	\[\beta_{2,E}^d(x,t)^2 \coloneq \inf_P \frac{1}{t^d}\int_{E\cap B(x,t)}\left(\frac{\dist(y,P)}{t}\right)^2d\hm^d(y),\]
	for which the infimum is taken over all $d$-planes $P$.
	We remark that this is just a corollary of the results of these papers, as they prove that such a result holds for arbitrary finite Borel measures $\mu$ with positive and finite upper density $\mu$-a.e. 
	In fact, a similar result also appears for Radon measures restricted to a set $E$  which satisfy a pointwise doubling condition in terms of Tolsa's $\alpha$-numbers, see \cite{ATT18}. 
	
	In Theorem 1.3 of \cite{ENV25}, Edelen, Naber, and Valtorta recover the rectifiability theorem of \cite{AT15} (the if direction) for general nonnegative Borel-regular measures with a uniform upper bound on lower density a.e.
	
	Unrectifiability is an inherently qualitative notion, and so we look to quantify it by examining the behavior of quantitatively (uniformly) rectifiable sets which approximate them; for a definition of uniformly rectifiable sets, see $\mathsection 2.4$.
	Given a Borel set $E$ with $\hm^d(E)<\infty$, it is well known that it admits a decomposition $E = \Gamma \cup A$ for which $\Gamma$ is $d$-rectifiable and $A$ is purely $d$-unrectifiable.
	If we know that a set $E$ has finite measure and is unrectifiable, then its purely unrectifiable part must have positive measure.
	It is clear that bi-Lipschitz images cannot intersect this purely unrectifiable part on a set of positive measure; however, one may consider how these bi-Lipschitz surfaces behave as they approach it.
	Here, we say that a mapping $f: (X,d_X)\rightarrow (Y,d_Y)$ is \textit{bi-Lipschitz} with constant $L\geq 1$ if 
	\[\frac{1}{L}d_X(x,y) \leq d_Y(f(x), f(y)) \leq Ld_X(x,y),\]
	for all $x,y\in X$; i.e., a bi-Lipschitz map is a Lipschitz map with a Lipschitz inverse. In this paper, we refer to a bi-Lipschitz image of a cube as a \textit{bi-Lipschitz surface}. 
	The goal of this paper is to quantify the blow-up of the Lipschitz constants of these surfaces by obtaining a lower bound in terms of an estimate on the Jones square function. 
	
	The sets that we study in this paper are Ahlfors-regular sets and lower content regular sets. We say that a set $E$ is \textit{$d$-Ahlfors-regular} if there is some $C\geq 1$ such that for every $x\in E$ and $0<r<\diam E$ we have that 
	\[\frac{1}{C}r^d \leq \hm^d(E\cap B(x,r)) \leq Cr^d.\]
	Similarly, a Borel measure $\mu$ is said to be \textit{$d$-Ahlfors-regular} if there is some $C\geq 1$ such that for every $x\in \spt{\mu}$ and $0<r<\diam(\spt{\mu})$ we have that 
	\[\frac{1}{C}r^d \leq \mu(B(x,r)) \leq Cr^d.\]
	A set $E$ is \textit{$(c,d)$-lower content regular} if for all $x\in E$ and $0<r< \diam E$, we have that 
	\[\hc^d(E\cap B(x,r)) \geq cr^d.\]
	Here, $\hc^d(E)$ denotes the $d$-dimensional Hausdorff content of the set $E$. We note that any set which is Ahlfors-regular is necessarily lower content regular, which can be seen by a covering argument. 
	
	Before stating the main theorems, we denote the discrete Jones square function by 
	\[J_{2,E}^{s_0,s_1}(x) = \sum_{k=s_0}^{s_1}\betasqSetCenterRadius{E}{x}{2^{-k}},\]
	and the content-based Jones function by
	\[\mathscr{J}_{2,E}^{s_0,s_1}(x) = \sum_{k=s_0}^{s_1}\check{\beta}_{2,E}^d(x,2^{-k})^2.\]
	for which $\check{\beta}_{2,E}^d$ is similar to $\beta_{2,E}^d$ but is defined as a Choquet integral with respect to Hausdorff content, see $\mathsection 2.3$. We assume that $s_0$ and $s_1$ are nonnegative integers. 
	
	For $d$-Ahlfors-regular sets in $\RR^n$, we prove the following:
	
	\begin{theorem}
		Let $E\subseteq\RR^n$ with $J_{2,E}^{s_0,s_1}(x)>M$ for all $x\in E$ and for some $M>0$. Fix $\epsilon>0$ so that $\e<2^{-s_1}$, and let $f:[0,1]^d \rightarrow \RR^n$ be a bi-Lipschitz map with constant $L$. Let $F = \Ima f$. Suppose that $E'\subseteq E\cap F_\e$ is $d$-Ahlfors-regular and satisfying the conditions
		\begin{itemize}
			\item[(i)]  There is an $\alpha>0$ such that $|X_E(2^{-s_0})\cap E'| > \alpha |X_E(2^{-s_0})|$
			\item[(ii)] There is an $\eta >0$ such that $J_{2,E'}^{s_0,s_1}(x)> \eta M$ for all $x\in E'$
		\end{itemize}
		Then, 
		\begin{equation}\label{1.1}
			\tag{1.1}
			\frac{\alpha}{2^{2d}s}\hm^d_{2^{-s_0}}(E)\left[\eta M - \frac{2^d}{3}\e^2\cdot(4^{s_1+1} - 4^{s_0})\right] \lesssim_{E,F,d} L^d.
		\end{equation}
	\end{theorem}
	Here the symbol $\lesssim_{E,F}$ means that the implied constants in the inequality depends on the Ahlfors-regularity constants of $E$ and $F$ and the uniform rectifiability constant of $F$. While these constants for $F$ in general depend on $L$, we state this theorem without the exact dependence for simplicity. One may see Corollary 1.3.1 and the Appendix for more detail. This same remark applies for Theorem 1.4. 
	
	Note that by the assumptions in the theorem we have that $\e < 2^{-s_1}$, and so if we let $\e = \theta2^{-s_1}$ for which $\theta\in (0,1)$, then we see that the error term is uniformly bounded from above:
	\[ \frac{2^d}{3}\e^2(4^{s_1+1} - 4^{s_0}) = \frac{2^d}{3}\theta^2(4 - 4^{s_0-s_1})\lesssim 1.\]
	We also note that the term $4^{s_0-s_1}$ contributes positively towards the lower bound: fewer scales correspond to a larger value of $L$.
	In other words, the faster the Jones function `diverges', the faster the Lipschitz constant blows-up. 
	
	The proof of Theorem 1.1 involves a comparison of $\beta$-numbers between sets, (\ref{3.1}), and we prove this inequality using the techniques used in proving Lemma 3.11 of \cite{Sch06}. While this inequality is already known, and in fact is known in a higher generality, we provide a new proof because the mechanism will be helpful in proving Theorem 1.4. We also provide a proof of a similar lemma for $\beta$-numbers defined for measures (Lemma 2.4), and also for $\alpha$-numbers (Lemma 2.6). 
	
	We also prove an analogous statement for lower content regular sets. One difference is that the (geometric) doubling condition no longer comes from the measure, but rather lower dimension is inherited through the lower content regularity, and the doubling dimension comes from the geometry of the set itself. This will be important in the proof, but we mention this fact here to briefly explain why the estimate in Theorem 1.3 depends on the Assouad dimension of $E$, see $\mathsection{2.2}$ for a definition. For Ahlfors-regular sets, the Assouad dimension is equal the Hausdorff dimension. 
	
	The following theorem is stated in higher generality than the other theorems, replacing a bi-Lipschitz image with a uniformly rectifiable set. A $d$-Ahlfors-regular set $F\subseteq \RR^n$ is said to be \textit{uniformly $d$-rectifiable} if, given $1 \leq q < \frac{2d}{d-2}$ for $d\geq 2$ or $1\leq q \leq \infty$ for $d=1$, $\beta_{q,F}^d(y,t)^2d\hm^d(y)\frac{dt}{t}$ is a Carleson measure on $F\times (0,\infty)$. For more detail, see $\mathsection{2.4}$. 
	
	\begin{theorem}
		Let $E \subseteq \RR^n$, fix $\epsilon>0$, and let $F$ be uniformly $d$-rectifiable.
		Suppose that $x_E\in E'\subseteq E\cap F_\e$ such that for all balls $B\subseteq 2B(x_E,2^{-s_0})$ centered on $E'$, $\hc^d(E'\cap B)\geq c'r_B^d$ for some $c'>0$, and satisfies $\mathscr{J}_{2,E'}^{s_0,s_1}(x_E)> M$ with $2^{-s_1}>\e$.  
		Then, 
		\begin{equation}\label{1.2}
			\tag{1.2}
			M - \frac{4^d}{3}\e^2\left(4^{s_1+1}-4^{s_0}\right) \lesssim_{E,d} A_FC_F,
		\end{equation}
		for which $A_F$ denotes the Ahlfors-regularity constant for $F$ and $C_F$ denotes the Carleson constant of $F$. 
		
	\end{theorem}
	
	We now present a global version of the previous theorem. 
	
	\begin{theorem}
		Let $E\subseteq\RR^n$ with $\mathscr{J}_{2,E}^{s_0,s_1}(x)>M$ for all $x\in E$ and for some $M>0$. Fix  $\epsilon>0$ so that $\e< 2^{-s_1}$, and let $F$ be uniformly $d$-rectifiable. Suppose that $E'\subseteq E\cap F_\e$ is $(c',d)$-lower content regular with $\dim_A(E')\coloneq A$ and satisfying the conditions
		\begin{itemize}
			\item[(i)] There is an $\alpha >0$ such that $|X_E(2^{-s_0})\cap E'| > \alpha|X_E(2^{-s_0})|$
			\item[(ii)] There is an $\eta >0$ such that $\mathscr{J}_{2,E'}^{s_0,s_1}(x)> \eta M$ for all $x\in E'$
		\end{itemize}
		Then,
		\begin{equation}\label{1.3}
			\tag{1.3}
			\frac{\alpha}{2^A}\hm_{2^{-s_0}}^d(E)\left[\eta M - \frac{4^d}{3}\e^2\left(4^{s_1+1}-4^{s_0}\right)\right]\lesssim_{E,d} A_FC_F(\diam F)^d,
		\end{equation}
		for which $A_F$ denotes the Ahlfors-regularity constant for $F$ and $C_F$ denotes the Carleson constant of $F$. 
	\end{theorem}
	
	We note that for a bi-Lipschitz image $F$, the Carleson constant is at most $L^{3d+4}$ (up to dimensional constants). To see this, refer to the Appendix. 
	
	\begin{corollary}
		Let $E\subseteq\RR^n$ with $\mathscr{J}_{2,E}^{s_0,s_1}(x)>M$ for all $x\in E$ and for some $M>0$. Fix  $\epsilon>0$ so that $\e< 2^{-s_1}$, and let $f:[0,1]^d \rightarrow \RR^n$ be a bi-Lipschitz map with Lipschitz constant $L$. Let $F = \Ima f$. Suppose that $E'\subseteq E\cap F_\e$ is $(c',d)$-lower content regular with $\dim_A(E')\coloneq A$ and satisfying the conditions
		\begin{itemize}
			\item[(i)] There is an $\alpha >0$ such that $|X_E(2^{-s_0})\cap E'| > \alpha|X_E(2^{-s_0})|$
			\item[(ii)] There is an $\eta >0$ such that $\mathscr{J}_{2,E'}^{s_0,s_1}(x)> \eta M$ for all $x\in E'$
		\end{itemize}
		Then, 
		\begin{equation}\label{1.3.1}
			\tag{1.3.1}
			\frac{\alpha}{2^A}\hm_{2^{-s_0}}^d(E)\left[\eta M - \frac{4^d}{3}\e^2\left(4^{s_1+1}-4^{s_0}\right)\right]\lesssim_{E,d,n} L^{5d+4}
		\end{equation}
	\end{corollary}
	
	For Ahlfors-regular sets, we also provide an estimate for when $\e:E\rightarrow (0,\infty)$ is nonconstant.
	In this case, we assume that the function $\e^2$ is an $A_1$ weight.
	Given a measure space $(X,\mu)$, a nonnegative locally integrable function $\omega:X \rightarrow [0,\infty]$ which is nonzero a.e. is said to be an \textit{$A_1$ weight with respect to the measure $\mu$} if there is a constant $C>0$ such that 
	\[C\omega(x) \geq \frac{1}{\mu(B(x,r))}\int_{B(x,r)} \omega(y)d\mu(y),\]
	for all $x\in X$ and $r>0$.
	In this paper, we will be taking $X = \RR^n$, and $\mu = \hm^d\restr\Omega$, for which $\Omega\subseteq \RR^n$ is a measurable set with $0<\hm^d(\Omega) < \infty$.
	The theory of $A_p$ weights is well studied, see Chapter 7 of \cite{Duo01} and the references therein for more information. 
	
	When the radius of the tubular neighborhood for $E$ is defined by the function $\e$, then being an $A_1$-weight makes sure that the thickness is not too erratic, and it allows us to control local averages of the radius. We require $\e^2$ to be an $A_1$ weight because we wish to control an $L^2$-average over balls.
	
	\begin{theorem}
		Let $M>0$, let $E\subseteq\RR^n$, and let $s_0:E\rightarrow \ZZ_{\geq 0}$ be such that given any $x\in E$, there are end scales $s_1(x)\in \ZZ_{\geq 0}$ for which $J_{2,E}^{s_0(x), s_1(x)}(x) > M$. 
		Let $\e: E \rightarrow (0,\infty)$ be such that $\e^2$ is an $A_1$-weight with respect to $\hm^d\restr E$ and $\e(x) < 2^{-s_1(x)}$ for all $x\in E$. Let $f:[0,1]^d\rightarrow\RR^n$ be a bi-Lipschitz map with constant $L$. Let $F = \Ima f$. Define
		\[E^{\e,F} = \{x\in E: B(x,\e(x))\cap F \neq \emptyset\}.\]
		Suppose that $E'\subseteq E^{\e,F}$ is $d$-Ahlfors regular satisfying 
		\begin{itemize}
			\item[(i)] There is an $\alpha>0$ such that $\hm^d(E') \geq \alpha \hm^d(E)$
			\item[(ii)] There is an $\eta > 0$ that $J_{2, E'}^{s_0(x), s_1(x)}(x) > \eta M$ for all $x\in E'$.
		\end{itemize}
		Then,
		\begin{equation}\label{1.4}
			\tag{1.4}
			\alpha\hm^d(E)\eta M -\int_{E'}\e^2(x)\cdot\frac{2^d}{3}\left(4^{s_1(x)+1}-4^{s_0(x)}\right)d\hm^d(x) \lesssim_{E,F,d} L^d.
		\end{equation}
	\end{theorem}
	
	By the assumption $\e(x) < 2^{-s_1(x)}$, we see that if $\e(x) = \theta(x)2^{-s_1(x)}$ for which $\theta(x)\in(0,1)$ for all $x$, then
	\[\int_{E'}\e^2(x)\cdot\frac{2^d}{3}\left(4^{s_1(x)+1}-4^{s_0(x)}\right)d\hm^d(x) = \frac{2^d}{3}\int_{E'}\theta^2(x)\left(4-4^{s_0(x)-s_1(x)}\right)d\hm^d(x) \lesssim \hm^d(E'),\]
	so in particular we have that 
	\[\alpha\hm^d(E)\left(\eta M - 2^d\right) \lesssim L^d,\]
	and so the inequality is nontrivial so long as $\eta M > 2^{d}$.
	
	We also state a result for measures which is analogous to Theorem 1.2. Here we make use of Tolsa's $\alpha$-numbers, which quantifies how close a measure is to being a constant multiple of Hausdorff measure restricted to a plane. See $\mathsection 2.5$ for more details on the relevant definitions of the $\alpha$-numbers, the metric $F_B$, and the square function $J_{\alpha,\mu}^{r,R}$ (which is defined analogously to the Jones square function, but using $\alpha$-numbers instead). 
	
	\begin{theorem}
		Let $\mu$ be a nonzero finite Borel measure supported on $\RR^n$, and suppose that for all $x\in \RR^n$, $J_{\alpha, \mu}^{r,R}(x)\geq M$ for some $M>0$. Given $0<\e<r$, let $\nu$ be a $d$-uniformly rectifiable measure with $F_B(\widetilde{\mu}, \widetilde{\nu}) < \e$ for all balls $B$, for which $\widetilde{\mu}\coloneq \frac{\mu\restr Q}{\mu(Q)}$ and $\widetilde{\nu}\coloneq \frac{\nu\restr Q}{\nu(Q)}$. Then, 
		\begin{equation}\label{1.5}
			\tag{1.5}
			M - \frac{\e^2}{2}\left( \frac{1}{r^2} - \frac{1}{R^2}\right) \lesssim A_\nu C_\nu,
		\end{equation}
		for which $A_\nu$ and $C_\nu$ are the Ahlfors-regular and uniform rectifiability constants, respectively. 
	\end{theorem}

	\subsection*{Acknowledgments}
	The author would like to thank his advisor Prof. Raanan Schul for the valuable discussions and for his patience throughout this project.

	\section{Preliminaries}
	
	We write $a\lesssim b$ if $a\leq Cb$ for some constant $C>0$, and $a\lesssim_{x_1,\dots,x_n} b$ if the constant $C = C(x_1,\dots,x_n)$ depends on the parameters $x_1,\dots, x_n$. We also write $a\sim b$ if $a\lesssim b \lesssim a$. Throughout this paper, when $E$ is a set, $a\lesssim_E b$ means that $a\leq C(E)b$ for which $C(E)$ depends on the constant of Ahlfors-regularity, lower content regularity, or uniform rectifiability (depending on the set $E$). 
	
	Given $\e >0$ we define the $\e$-neighborhood of a set $A$ to be 
	\[A_\e := \{x\in \RR^n: d(x,A) < \e\}.\]
	
	Suppose that $\mathcal{P}(X)$ denotes the space of probability measures on $X$, for which $(X,d)$ is a locally compact and separable metric space.
	Given $1\leq p < \infty$, we define the set of probability measures with finite $p$-moment as
	\[\mathcal{P}_p(X)\coloneq \{\mu\in \mathcal{P}(X): \int_X d(x,x_0)^pd\mu(x) < \infty \text{ for some } x_0\in X\}.\]
	Note that the definition is independent of the choice of $x_0$. 
	
	Given $\mu,\nu \in \mathcal{P}_p(X)$, the $p$-Wasserstein distance between $\mu$ and $\nu$ is defined as 
	\[W_p(\mu,\nu) \coloneq \left(\inf_{\gamma\in \Gamma(\mu,\nu)}\int_{X\times X}d(x,y)^pd\gamma(x,y)\right)^{1 /p},\]	
	for which the infimum is taken over all couplings $\gamma\in \Gamma(\mu,\nu)$.
	The $p$-Wasserstein distance is a metric on $\mathcal{P}_p(X)$. 
	
	For an introductory text on Wasserstein distance, see \cite{FG23}. 	
	
	\subsection{Hausdorff measure and content}
	Given a subset $E\subseteq \RR^n$, $d>0$, and $0<\delta \leq \infty$, we let 
	\[\hm_{\delta}^d(E):= \inf\left\{\sum (\diam E_j)^d: E\subseteq \bigcup E_j, \diam E_j \leq \delta\right\},\]
	for which the infimum is taken over all covers of $E$ by sets of diameter less than or equal to $\delta$. The $d$-dimensional Hausdorff content of $E$ is defined as $\hc^d(E)$. 
	
	The $d$-dimensional Hausdorff measure of $E$ is defined as 
	\[\hm^d(E) = \lim_{\delta\rightarrow 0}\hm_\delta^d(E).\]
	For more information, refer to \cite{Mat95}. 
	
	\subsection{Maximal nets and doubling spaces}
	Given a metric space $(M,d)$ and $\delta >0$, a \textit{maximally separated $\delta$-net} is a collection of points $X_M(\delta)$ such that $d(x,y) \geq \delta$ whenever $x, y\in X_M(\delta)$ are distinct and $M = \bigcup_{x\in X_M(\delta)}B(x,\delta)$. In this paper, the metric space will always be a subset of Euclidean space, and the distance is the usual Euclidean distance. 
	
	The \textit{Assouad dimension} of $M$, denoted by $\dim_A(M)$, is the infimal $a>0$ for which the following condition holds: 
	there are constants $C>0$ and $a >0$ such that for every ball $B_r$ in $M$, one has that
	\[|X_{M\cap B_r}(\delta r)| \leq C\delta^{-a}, \quad 0 < \delta \leq \frac{1}{2}.\]
	
	We note that $\dim_A(M) \geq \dim_H(M)$, for which $\dim_H(M)$ denotes the Hausdorff dimension of $M$. 
	To see why this is the case, let $x\in M$, $r>0$, and let $a\coloneq \dim_A(M)$. Then, take $a < s < \varrho$, and note that by definition of the Assouad dimension one has that  \(|X_{M\cap B_r}(\delta r)| \leq C\delta^{-s}\) for \(0<\delta\leq 1/2\). Then, it is clear that 
	\[\hm_{\delta r}^\varrho(M\cap B(x,r)) \leq |X_{M\cap B_r}(\delta r)|(2\delta r)^\varrho \lesssim_{\varrho} \delta^{\varrho-s}r^\varrho.\]
	Thus, taking $\delta\rightarrow 0$, one has that $\hm^\varrho(M\cap B(x,r)) = 0$, and so $\dim_H(M\cap B(x,r)) \leq \varrho$. Taking $\varrho\rightarrow a$ we have that $\dim_H(M\cap B(x,r)) \leq \dim_A(M)$. Since Hausdorff dimension is stable under countable unions, it follows that $\dim_H(M)\leq \dim_A(M)$. 
	
	$M$ is said to be \textit{doubling} if $\dim_A(M) < \infty$. Since we are studying sets in Euclidean space, every set inherits the doubling dimension of the ambient space; in particular, every subset of $\RR^n$ is doubling with Assouad dimension at most $n$.

	\subsection{Jones' $\beta$-numbers and variants}
	A set $E$ is said to be \textit{$d$-Ahlfors-regular} if there is a uniform constant $C\geq 1$ such that for every $x\in E$ and $0<r<\diam E$ we have that 
	\[\frac{1}{C}r^d \leq \hm^d(E\cap B(x,r)) \leq Cr^d.\]
	The definition of $d$-Ahlfors-regular does not require that $d$ be an integer; however, throughout this paper we will assume that $d$ is integer valued. If $E$ is a $d$-dimensional Ahlfors-regular set in $\RR^n$ and $B$ is a ball with radius $r_B$, then for $1\leq q < \infty$, the $L^q$-Jones' $\beta$-numbers (defined by David and Semmes, see\cite{DS91}) are defined as 
	\[\beta_{q,E}^d(B) = \inf_P\left(\frac{1}{r_B^d}\int_{E\cap B}\left(\frac{\dist(y,P)}{r_B}\right)^qd\hm^d(y)\right)^{1/q},\]
	for which the infimum is taken over all $d$-planes $P$. The original Jones' $\beta$-numbers (defined by Jones in \cite{Jon90}) can be thought of as an $L^\infty$ version of this quantity:
	\[\beta_{E}^d(B) \coloneq \beta_{\infty, E}^d(B)= \inf_P \sup_{y\in E\cap B}\frac{\dist(y,P)}{r_B}, \]
	or in other words, $\beta_{q,E}^d(B)$ is essentially an $L^q$-average of $\beta_{E}^d(B)$. 	
	
	A set $E\subseteq \RR^n$ is \textit{$(c,d)$-lower content regular} if for all $x\in E$ and $0<r<\diam(E)$, we have that 
	\[\hc^d(E\cap B(x,r)) \geq cr^d.\]
	
	For sets which are lower-content regular, Azzam and Schul in \cite{AS19} define a new $\beta$-number by replacing the above expression with a Choquet integral with respect to Hausdorff content:
	\begin{align*}
		\check{\beta}_{q,E}^d(B) =& \inf_P\left(\frac{1}{r_B^d}\int_{E\cap B}\left(\frac{\dist(y,P)}{r_B}\right)^qd\hc^d(y)\right)^{1/q} \\
		=& \inf_P\left(\frac{1}{r_B^d}\int_0^\infty \hc^d(\{x\in E\cap B: \dist(x,P) > tr_B\})t^{q-1}dt\right)^{1/q}.
	\end{align*}
	for which the infimum is taken over all $d$-planes $P$. If $E$ is $d$-Ahlfors regular, we have that $\check{\beta}_{q,E}^d\sim \beta_{q,E}^d$. For a fixed plane $P$, we also write 
	\[\check{\beta}_{q,E}^d(B,P) = \left(\frac{1}{r_B^d}\int_{E\cap B}\left(\frac{\dist(y,P)}{r_B}\right)^qd\hc^d(y)\right)^{1/q}.\]
	
	The Jones $\beta$-numbers quantify how close a set $E$ is to being a $d$-plane at a particular location and scale. The $\beta$-numbers satisfy some nice properties, but in particular there is a sort of monontonicity property and transference property that will be useful in this paper:
	
	\begin{lemma}[Monotonicity of $\beta$-numbers; (\cite{AS19}, Lemma 2.14)]
		Let $1\leq q < \infty$ and let $E\subseteq \RR^n$. Then, if $B_1$ and $B_2$ are balls whose centers lie in $E$ and $B_1 \subseteq B_2$, then 
		\[\check{\beta}_{q,E}^d(B_1) \leq \left(\frac{r_{B_2}}{r_{B_1}}\right)^{ \frac{d+q}{q}}\check{\beta}_{q,E}^d(B_2).\]
	\end{lemma}
	
	\begin{lemma}[Transference of $\beta$-numbers; (\cite{AS19}, Lemma 2.21)]
		Let $1\leq q < \infty$ and $E_1, E_2\subseteq \RR^n$. Suppose that for $j=1,2$, $B^j$ is a ball centered on $E_j$ with $r_{B^1} = r_{B^2}$ so that $B^1 \subseteq 2B^2$. Suppose that for $j=1,2$ and all balls $B\subseteq 2B^j$ centered on $E_j$ we have that $\hc^d(B\cap E_j) \geq cr_B^d$ for some $c>0$. Then
		\[\check{\beta}_{q,E_1}^d(B^1,P) \lesssim_{c,q} \check{\beta}_{q,E_2}^d(2B^2,P) + \left(\frac{1}{r_{B^1}^d}\int_{E_1\cap2B^1}\left(\frac{\dist(y,E_2)}{r_{B^1}}\right)^qd\hc^d(y)\right)^{1/q}.\]
	\end{lemma}
	
	As previously mentioned, we prove a weaker version of Lemma 2.2 in Lemma 3.1 for Ahlfors-regular sets because the method of proof will be useful in proving Theorem 1.3. 	
	
	The (discrete) \textit{Jones square function} is defined as
	
	\[J_{2,E}^{s_0,s_1}(x) \coloneq \sum_{k=s_0}^{s_1}\beta_{2,E}^d(x,2^{-k})^2, \qquad \mathscr{J}_{2,E}^{s_0,s_1}(x) \coloneq \sum_{k=s_0}^{s_1}\check{\beta}_{2,E}^d(x,2^{-k})^2.\]
	The integers $s_0$ and $s_1$ are called the \textit{initial} and \textit{end scales} respectively. If no scales are specified, then take $s_0 = 0$ and $s_1 = \infty$.
	
	We note that the Jones square function (at scale $1$) is often defined as 
	\[J'_{2,E}(x) \coloneq \int_0^1\beta_{2,E}^d(x,t)^2\frac{dt}{t},\]
	and it is comparable to the discrete version $J_{2,E}$ up to constants depending on dimension and the Ahlfors-regularity constant of $E$. 
	
	One can also define the $\beta$-numbers with respect to a locally finite Borel measure $\mu$. 
	Given a locally finite Borel measure $\mu$ on $\RR^n$ and any bounded Borel set $Q\subseteq \RR^n$, define 
	\[\beta_q^d(\mu,Q)^q \coloneq \inf_P\int_Q\left( \frac{\dist(x,P)}{\diam Q}\right)^q\frac{d\mu(x)}{\mu(Q)},\]
	for which the infimum is taken over all $d$-planes $P$ in $\RR^n$. If $\mu(Q) = 0$, then we interpret $\beta_2^d(\mu,Q) = 0$.
	
	We note that $Q$ is often to be taken as a cube in this definition. Throughout this paper, we will primarily be working with $q=2$. Additionally, we will also be dropping the dimension $d$ in the notation, hence writing $\beta_2^2(\mu,Q) = \beta_2^d(\mu,Q)^2$, as it will be fixed for the remainder of the paper. 
	
	We will not be using the following two lemmas in this paper; however, we include them for completion, as they relate to the previous two lemmas. 
	
	\begin{lemma}[Monotonicity of $\beta$-numbers]
		Given a locally finite Borel measure $\mu$ on $\RR^n$ and bounded Borel sets $Q\subseteq Q'$, we have that 
		\[\beta_{q}^q(\mu,Q) \leq \left(\frac{\diam(Q')}{\diam(Q)}\right)^q\frac{\mu(Q')}{\mu(Q)}\beta_q^q(\mu,Q').\]		
	\end{lemma}
	\begin{proof}[Proof of Lemma 2.1]
		Let $P'$ denote the infimizing plane in the definition of $\beta_q(\mu,Q')$. Then, we have that 
		\begin{align*}
			\beta_q^q(\mu,Q) \leq& \int_Q\left(\frac{\dist(x,P')}{\diam(Q)}\right)^q \frac{d\mu(x)}{\mu(Q)} \\
			\leq& \left(\frac{\diam(Q')}{\diam(Q)}\right)^q\frac{\mu(Q')}{\mu(Q)}\int_{Q'}\left(\frac{\dist(x,P')}{\diam(Q')}\right)^q \frac{d\mu(x)}{\mu(Q')} \\
			=& \left(\frac{\diam(Q')}{\diam(Q)}\right)^q\frac{\mu(Q')}{\mu(Q)}\beta_q^q(\mu,Q').
		\end{align*}
	\end{proof}

	\begin{lemma}[Transference of $\beta$-numbers]
		Given measures $\mu$, $\nu$ and a bounded Borel set $Q$, we have that 
		\[|\beta_q^q(\mu,Q) - \beta_q^q(\nu,Q)| \lesssim \left(\frac{W_q(\widetilde{\mu},\widetilde{\nu})}{\diam(Q)}\right)^q,\]
		for which $\widetilde{\mu}$ and $\widetilde{\nu}$ are the probability measures defined by 
		\(\widetilde{\mu}\coloneq \frac{\mu\restr Q}{\mu(Q)}, \widetilde{\nu}\coloneq \frac{\nu\restr Q}{\nu(Q)}.\)
		
	\end{lemma}
	\begin{proof}[Proof of Lemma 2.2]
		Given a bounded Borel set $Q$, we let 
		\[\widetilde{\mu}\coloneq \frac{\mu\restr Q}{\mu(Q)}, \qquad \widetilde{\nu}\coloneq \frac{\nu\restr Q}{\nu(Q)}.\]
		Now, let $P$ be any $d$-plane, and define $\phi(x) = \dist(x,P)$. Then, by definition we have that
		\[\beta_q^q(\mu,Q) \leq \int\left( \frac{\dist(x,P)}{\diam(Q)}\right)^q d\widetilde{\mu}(x) = \frac{1}{\diam(Q)^q}\int \phi(x)^q d\widetilde{\mu}(x),\]
		and so 
		\[\beta_q(\mu,Q)\diam(Q) \leq \left\{\int\phi(x)^qd\widetilde{\mu}(x)\right\}^{1 /q}.\]
		Given any coupling $\gamma\in \Gamma(\widetilde{\mu}, \widetilde{\nu})$, we have that 
		\[\int\phi(x)^qd\widetilde{\mu}(x) = \iint\phi(x)^qd\gamma(x,y), \qquad \int\phi(y)^qd\widetilde{\nu}(y) = \iint\phi(y)^qd\gamma(x,y).\]
		
		So, we write
		\begin{equation*}
			\int\phi(x)^qd\widetilde{\mu}(x) = \iint\phi(x)^qd\gamma(x,y) = \iint[(\phi(x)-\phi(y))+\phi(y)]^qd\gamma(x,y).
		\end{equation*}
		Hence, it follows by Minkowski's inequality and the fact that $\phi$ is $1$-Lipschitz that 
		\begin{align*}
			\beta_q(\mu,Q)\diam(Q) \leq& \left(\iint|\phi(x)-\phi(y)|^qd\gamma(x,y)\right)^{1 /q} + \left(\iint|\phi(y)|^qd\gamma(x,y)\right)^{1 /q} \\
			\leq& \left(\iint|x-y|^qd\gamma(x,y)\right)^{1 /q} + \left(\int|\phi(y)|^qd\widetilde{\nu}(y)\right)^{1 /q} \\
			=& \left(\iint|x-y|^qd\gamma(x,y)\right)^{1 /q} + \left(\int_Q|\dist(y,P)|^q \frac{d\nu(y)}{\nu(Q)}\right)^{1 /q}.
		\end{align*}
		So, after raising both sides to the power $q$, dividing by $\diam(Q)^q$, and taking the infimum over all couplings $\gamma\in\Gamma(\widetilde{\mu},\widetilde{\nu})$ and $d$-planes $P$, it follows that
		\[\beta_q^q(\mu,Q) \lesssim_q \beta_q^q(\nu,Q) + \left(\frac{W_q(\widetilde{\mu},\widetilde{\nu})}{\diam(Q)}\right)^q,\]
		and so the Lemma is proven after doing the same argument but with bounding $\beta_q(\nu,Q)$ instead of $\beta_q(\mu,Q)$. 	
	\end{proof}

	\subsection{Rectifiable and Uniformly Rectifiable Sets}	
	A set $E \subseteq \RR^n$ is said to be \textit{$d$-rectifiable} if there are countably many Lipschitz maps $f_j:\RR^d\rightarrow \RR^n$ such that 
	\[\hm^d\left(E\backslash\bigcup_{j=1}^\infty f_j(\RR^d)\right) = 0.\]
	We remark that this definition is sometimes referred to as being countably $d$-rectifiable. Equivalently, one may use mappings $\varphi_j: A_j \subseteq \RR^d \rightarrow \RR^n$ which are bi-Lipschitz. A set which is not $d$-rectifiable is said to be \textit{$d$-unrectifiable}. A set $E \subseteq \RR^n$ is said to be \textit{purely $d$-unrectifiable} if $\hm^d(E\cap \Gamma) = 0$ for any $d$-rectifiable set $\Gamma$. 
	
	There are several geometric characterizations of rectifiability for measurable sets of finite measure, see \cite{Mat95} and \cite{Mat22}. 
	
	A $d$-Ahlfors-regular set $E\subseteq \RR^n$ is said to be \textit{uniformly $d$-rectifiable} if, given $1 \leq q < \frac{2d}{d-2}$ for $d\geq 2$ or $1\leq q \leq \infty$ for $d=1$, $\beta_{q,E}^d(y,t)^2d\hm^d(y)\frac{dt}{t}$ is a Carleson measure on $E\times (0,\infty)$; that is, there is a constant $C$ such that 
	\[\int_{y\in E\cap B(x,r)}\int_{0<t\leq r}\beta_{q,E}^d(y,t)^2d\hm^d(y)\frac{dt}{t} \leq Cr^d \qquad \text{for} \  x\in E \ \text{and} \  r>0.\]
	This characterization of uniform rectifiability is often referred to as ``the geometric lemma" or ``the $(2,q)$-geometric lemma". 
	This condition can fail if one assumes that $E$ is just $d$-rectifiable, see \cite{GMcC21}. 
	
	The fact that uniform rectifiability can be characterized by $L^q$-$\beta$-numbers, with appropriate values of $q$, marks a stark contrast from rectifiable sets. Indeed, the characterization of rectifiability in terms of the $L^2$-Jones function only holds for the case when $q=2$, see \cite{Tol19}. It is in light of this fact that we restrict to the usage of $L^2$-$\beta$-numbers in this paper. 
	
	We make a remark that a bi-Lipschitz image of the unit cube in $\RR^d$ (i.e. a bi-Lipschitz surface) is uniformly $d$-rectifiable. This follows immediately from the equivalent definition of having Big Pieces of bi-Lipschitz Images of $\RR^d$ (BPBI). A $d$-Ahlfors-regular set $E\subseteq \RR^n$ has BPBI if there are constants $\theta > 0$ and $L>0$ such that for every ball $B$ centered on $E$, there is a compact set $K\subseteq\RR^d$ and a mapping $f:K\rightarrow \RR^n$ such that $f$ is bi-Lipschitz with $\text{Lip}(f) \leq L$ and 
	\[\hm^d(E\cap f(K)\cap B) \geq \theta\hm^d(E\cap B).\]
	
	There are many different characterizations for uniform rectifiability in Euclidean space, see \cite{DS91} and \cite{DS93} for other equivalent definitions. 	
	
	\subsection{Tolsa's $\alpha$-numbers}
	
	Given two measures $\mu$, $\nu$ and an open ball $B$, define 
	\[F_B(\mu, \nu) \coloneq \sup\left\{\left|\int\phi d\mu - \int\phi d\nu\right|: \phi\in\text{Lip}_1(B)\right\},\]
	for which 
	\[\text{Lip}_1(B) \coloneq \{\phi: \text{Lip}(\phi)\leq 1, \text{spt}(\phi)\subseteq B\}\]
	and $\text{Lip}(\phi)$ refers to the Lipschitz constant of $\phi$. 
	
	Note that on the space of finite Borel measures supported on $B$, $F_B$ is a metric.
	The quantity $F_B$ measures weak convergence of the measures.
	$F_B$ is also related to the $1$-Wasserstein distance from transport theory via the Kantorovich duality theorem (see Proposition 2.6.6 in \cite{FG23}). 
	
	Given a measure $\mu$ and a natural number $d$, we define 
	\[\alpha_\mu^d(B)\coloneq \frac{1}{r_B\mu(B)}\inf_{c\geq0, P}F_B(\mu,c\hm^d\vert_P),\]
	for which the infimum is taken over all $c\geq 0$ and all $d$-planes $P$. These $\alpha$-numbers quantify how close a measure is to being a constant multiple of Hausdorff measure restricted to a plane.
	
	Similar to $\beta$-numbers, the $\alpha$-numbers also satisfy monotonicity and transference lemmas. 
	
	\begin{lemma}[Monotonicity of $\alpha$-numbers; (\cite{ATT18}, Lemma 3.1)]
		Given $x,y\in \RR^n$ with $B(x,r)\subseteq B(y,R)$, then 
		\[\alpha_\mu(x,r) \leq \frac{R\mu(B(y,R))}{r\mu(B(x,r))}\alpha_\mu(y,R).\]		
	\end{lemma}
	
	\begin{lemma}[Transference of $\alpha$-numbers]
		Given measures $\mu$, $\nu$ and an open ball $B$, we have that 
		\[|\alpha_\mu^d(B) - \alpha_\nu^d(B)| \leq \frac{F_B(\mu,\nu)}{r_B\mu(B)} + \left| \frac{\mu(B)-\nu(B)}{\mu(B)}\right|.\]
	\end{lemma}
	\begin{proof}[Proof of Lemma 2.4]
		For any measure $\xi$, define $A_\xi \coloneq \inf_{c\geq 0, P} F_B(\xi,c\hm^d\vert_P)$. Then, if $\sigma = c\hm^d\vert_P$, it follows by the triangle inequality of $F_B$ (which always holds) that 
		\[F_B(\mu,\sigma) \leq F_B(\mu,\nu) + F_B(\nu,\sigma).\]
		After taking the infimum over $c$ and $P$, we have that 
		\[|A_\mu - A_\nu|\leq F_B(\mu,\nu).\]
		Hence, we have that
		
		\[|\alpha_\mu^d(B) - \alpha_\nu^d(B)| = \frac{1}{r_B}\left| \frac{A_\mu}{\mu(B)} - \frac{A_\nu}{\nu(B)}\right|
		\leq \frac{|A_\mu - A_\nu|}{r_B\mu(B)} + \frac{A_\nu}{r_B}\left| \frac{1}{\mu(B)} - \frac{1}{\nu(B)}\right|.\]
		Note that for any $\phi\in \Lip_1(B)$, that $|\phi|\leq r_B$, and so
		\[A_\nu \leq F_B(\nu,0) \leq \sup_{\phi\in\Lip_1(B)}\int_B|\phi|d\nu \leq r_B\nu(B).\]
		Hence, it follows that 
		\[|\alpha_\mu^d(B) - \alpha_\nu^d(B)| \leq \frac{F_B(\mu,\nu)}{r_B\mu(B)} + \left| \frac{\mu(B)-\nu(B)}{\mu(B)}\right|.\]
	\end{proof}
	
	The transference property for $\alpha$-numbers appears to be somewhat weaker than that of $\beta$-numbers, however, we can improve this lemma by noting that $\alpha$-numbers are invariant under normalization of the measure, i.e. given $B$ and $\mu$, letting $\widetilde{\mu} = \frac{\mu\restr B}{\mu(B)}$, we have that 
	\[\alpha_\mu^d(B) = \alpha_{\widetilde{\mu}}^d(B).\]
	This is also the case with $\beta$-numbers. So, the transference lemma can be improved: 
	\begin{corollary}[Normalized Transference of $\alpha$-numbers]
		Given measures $\mu$, $\nu$ and an open ball $B$, we have that 
		\[|\alpha_\mu^d(B) - \alpha_\nu^d(B)| \leq \frac{F_B(\widetilde{\mu},\widetilde{\nu})}{r_B},\]
		for which $\widetilde{\mu}\coloneq \frac{\mu\restr Q}{\mu(Q)}$ and $\widetilde{\nu}\coloneq \frac{\nu\restr Q}{\nu(Q)}$.
	\end{corollary}	
	
	As before with $\beta$-numbers, the $\alpha$-numbers give a characterization of uniform rectifiability of measures. Here, we say that a $d$-Ahlfors-regular measure is uniformly $d$-rectifiable if its support is uniformly $d$-rectifiable. We state the geometric lemma for $\alpha$-numbers below:
	\begin{lemma}[Geometric Lemma for Measures, \cite{Tol09}]
		Suppose $\mu$ is a nonzero finite Borel measure supported on $\RR^n$. If $\mu$ is $d$-Ahlfors-regular, then $\mu$ is uniformly $d$-rectifiable if and only if for all $x\in \RR^n$ and $R>0$,
		\[\int_{B(x,R)}\int_0^R \alpha_\mu^d(y,t)^2d\mu(y)\frac{dt}{t}\lesssim R^d.\]
	\end{lemma}	
	We define a truncated Jones' square function using Tolsa's $\alpha$-numbers
	\[J_{\alpha, \mu}^{r,R}(x) \coloneq \int_r^R\alpha_\mu^d(x,t)^2 \frac{dt}{t}. \]

	\section{Proofs of Main Results}	
	We begin by proving the main lemma to be used in the proof of Theorem 1.1. 
	\begin{lemma}[Transference of $\beta$-numbers, Ahlfors-regular Case]
		Let $E$, $E'$, and $F$ be $d$-Ahlfors-regular in $\RR^n$ for which $E'\subseteq E\cap F_\e$ for some $\e>0$. Then, for any $x\in E'$ and $B = B(x,r_B)$ with $r_B = 2^{-k}$ for some $s_0\leq k \leq s_1$,
		\begin{equation}\label{3.1}
			\tag{3.1}
			\beta_{2,E'}^d(x,2^{-k})^2 \lesssim \beta_{2,F}^d(x,2^{1-k})^2 + \frac{1}{r_B^d}\int_{z\in E' \cap 2B}\left(\frac{\dist(z,F)}{r_B}\right)^2d\hm^d(z).
		\end{equation}
	\end{lemma}
	
	\begin{remark}
		Lemma 3.1 is not stated in the most general form. One can easily compare two sets $E_1$ and $E_2$ by their $L^q$-$\beta$-numbers by following the same steps and making the necessary adjustments. For a more general statement, see Lemma 2.21  of \cite{AS19}. We simply prove the specific statement that we need in the proof of Theorem 1.1.
	\end{remark}
	
	\begin{proof}[Proof of Lemma 3.1]
		Let $x\in E'$, and let $k \in \{s_0, \dots, s_1\}$ be an integer, and let $B = B(x,2^{-k})$. Let $\e>0$ be small enough so that $\e < 2^{-s_1}$. 
		
		Let $\DD_{E' \cap B, m}^d$ denote a separated net consisting of $\lceil\frac{1}{C_{E'}}2^{md}\rceil$ points in $E' \cap B$ which is a subset of a maximally $\diam(E' \cap B)2^{-m}$-separated net. 
		Here, $\lceil a\rceil$ denotes the greatest least integer greater than $a$. 
		In the following computation, we will be dropping the Ahlfors-regularity constant $C_{E'}$. 
		Since the dimension $d$ will be fixed throughout this proof, we will write $\DD_{A,m} = \DD_{A,m}^d$ for some set $A$. 
		
		Let $N_0, N_1$ be chosen large enough so that for any $m\geq N_0$ and $l \geq N_1$, 
		\begin{align*}
			\frac{1}{r_B^d}\int_{E' \cap B}\dist(\cdot, P)^2 \sim& 2^{-md}\sum_{y\in \DD_{E' \cap B, m}}\dist(y, P)^2, \\
			\frac{1}{r_B^d}\int_{E' \cap B}\dist(\cdot, F)^2 \sim& 2^{-md}\sum_{y\in \DD_{E' \cap B, m}}\dist(y, F)^2, \\
			\frac{1}{(2r_B)^d}\int_{F \cap 2B}\dist(\cdot, P)^2 \sim& 2^{-ld}\sum_{y\in \DD_{F \cap 2B, l}}\dist(y, P)^2,
		\end{align*}
		for a given $d$-plane $P$.  Write
		\[\DD_{E' \cap B, N_0} = \{x_1, x_2, \dots\},\]
		for which
		\[\dist(x_j, F) \leq \dist(x_{j+1}, F).\]
		We also assume that $N_1$ is large enough so that $\e > \dist(x_1,F) > 2^{-N_1}$, and we let $N = \max\{N_0,N_1\}$.
		We define a mapping $\varphi:\DD_{E' \cap B, N_0} \rightarrow \mathcal{P}(\DD_{F\cap 2B,N})$, for which $\mathcal{P}(X)$ denotes the space of probability measures on $X$, as follows.
		
		Let 
		\[\Phi_j = \{y\in\DD_{F\cap 2B,N}: d(y,x_j) < 2\dist(x_j, F)\}, \]
		which is nonempty because $2^{-N_1} < \dist(x_j,F)$. Let $\varphi(x_1)$ be the uniform probability measure on $\Phi_1$. 
		Given $\varphi(x_1), \dots, \varphi(x_{k-1})$, we define $\varphi(x_k)$ as the probability measure on $\Phi_k$, so that the measure 
		\[\sum_{j\leq k}\varphi(x_j)\vert_{\Phi_k}\]
		is as close as possible to $k$ times the uniform distribution on $\Phi_k$ in the sup norm. That is, $\varphi(x_k)$ is chosen to minimize
		\[\sup_{x\in\Phi_k}\left|\sum_{j\leq k}\varphi(x_j)(x) -\frac{k}{|\Phi_k|}\right|.\]
		This lets the distribution of mass be as uniform as possible. 
		
		We claim that for any $y\in \DD_{F\cap 2B,N}$, 
		\begin{equation}\label{3.2}
			\tag{3.2}
			2^{-N_0d}\sum_{x\in\DD_{E' \cap B, N_0}}\varphi(x)\{y\} \leq C2^{-Nd}	
		\end{equation}
		for which $C$ is a constant depending only on the Ahlfors-regularity constant for $F$, $E'$, and the dimension $d$ (in particular, $C$ is independent of $N$ and $N_0$). 
		To prove this claim, we assume for the sake of contradiction that the inequality is false. Let $k$ be the largest integer for which $\varphi(x_k)\{y\} > 0$. 
		By the construction of $\varphi(x_k)$, it follows that for any $y'\in \Phi_k$
		\[\sum_{j\leq k}\varphi(x_j)\{y'\} \geq \sum_{j\leq k}\varphi(x_j)\{y\} \geq C2^{(N_0-N)d}.\]
		Summing over $\Phi_k$, we have that
		\[\sum_{y'\in \Phi_k}\sum_{j\leq k}\varphi(x_j)\{y'\} \geq |\Phi_k|C2^{(N_0-N)d} \gtrsim C2^{N_0d}\cdot \frac{\dist(x_k,F)^d}{\hm^d(F\cap 2B)},\]
		for which the second inequality uses the fact that 
		\[|\Phi_k| \gtrsim 2^{Nd}\cdot \frac{\dist(x_k,F)^d}{\hm^d(F\cap 2B)}.\]
		From the definition of $k$, it follows that the nonzero terms for the sum above is due to the $x_j$'s such that 
		\[d(x_j, x_k) \leq 8\dist(x_k, F).\]
		Hence, if we let $A\coloneq \sum_{y'\in \Phi_k}\sum_{j\leq k}\varphi(x_j)\{y'\} <\infty$, then we have that 
		\[A \gtrsim C2^{N_0d}\cdot\frac{1}{8^d}\cdot\frac{d(x_j,x_k)^d}{\hm^d(F\cap 2B)}.\]
		By definition of $\DD_{E'\cap B, N_0}$, we have that 
		\[A \gtrsim \frac{C}{8^d}\cdot \frac{\hm^d(E' \cap B)}{\hm^d(F\cap 2B)}\]
		Hence, 
		\[ \hm^d(F\cap B(y,4r_B)) \gtrsim A\hm^d(F\cap 2B) \gtrsim_d \frac{C}{C_{E'}}r_B^d,\]
		for which $y\in F\cap 2B$. 
		Then by enlarging $C$ one contradicts Ahlfors-regularity of $F$, and so this proves claim (\ref{3.2}). 		
		
		With the mapping $\varphi$ constructed, we may now transfer the $\beta$-numbers from $E'$ to $F$. 
		Given $\xi \in \DD_{E' \cap B, N_0}$ and a $d$-plane $P$, we have that for $y\in \DD_{F\cap 2B,N}$, we have that
		\[\dist(\xi,P)^2 \lesssim \dist(\xi,F)^2 + \dist(y,P)^2,\]
		and so 
		\[\varphi(\xi)\{y\}\dist(\xi,P)^2 \lesssim \varphi(\xi)\{y\}\dist(\xi,F)^2 + \varphi(\xi)\{y\}\dist(y,P)^2,\]
		hence summing over $y\in\text{spt}\varphi(\xi)$, we have that 
		\[\dist(\xi,P)^2 \lesssim \dist(\xi,F)^2 + \sum_{y\in \text{spt}\varphi(\xi)}\varphi(\xi)\{y\}\dist(y,P)^2.\]
		Summing over $\xi\in\DD_{E' \cap B, N_0}$, 
		\[\sum_{\xi\in\DD_{E' \cap B, N_0}}\dist(\xi,P)^2 \lesssim \sum_{\xi\in\DD_{E' \cap B, N_0}}\dist(\xi,F)^2 + \sum_{\xi\in\DD_{E' \cap B, N_0}}\sum_{y\in \text{spt}\varphi(\xi)}\varphi(\xi)\{y\}\dist(y,P)^2.\]
		Applying Fubini's Theorem and (\ref{3.2}), we have 
		\[\sum_{\xi\in\DD_{E' \cap B, N_0}}\dist(\xi,P)^2 \lesssim \sum_{\xi\in\DD_{E' \cap B, N_0}}\dist(\xi,F)^2 + C2^{(N_0-N)d}\sum_{y\in \DD_{F\cap 2B,N}}\dist(y,P)^2.\]
		Hence, 
		\[2^{-N_0d}\sum_{\xi\in\DD_{E' \cap B, N_0}}\dist(\xi,P)^2 \lesssim 2^{-N_0d}\sum_{\xi\in\DD_{E' \cap B, N_0}}\dist(\xi,F)^2 + 2^{-Nd}\sum_{y\in \DD_{F\cap 2B,N}}\dist(y,P)^2.\]
		After dividing by $r_B^2$, comparing these sums with their continuous counterparts, and taking the infimum over $d$-planes, we arrive with the following comparison of $\beta$-numbers:
		\begin{equation*}
			\beta_{2,E'}^d(x,2^{-k})^2 \lesssim \beta_{2,F}^d(x,2^{1-k})^2 + \frac{1}{r_B^d}\int_{z\in E' \cap 2B}\left(\frac{\dist(z,F)}{r_B}\right)^2d\hm^d(z). \qedhere
		\end{equation*}
	\end{proof}
	
	\begin{proof}[Proof of Theorem 1.1]
		
		Given a maximally separated net $X_E(2^{-s_0})$, consider the collection of balls $B_j\coloneq B(x_j, 2^{-s_0})$ which covers $E$.	Let $x\in E' \cap X_E(2^{-s_0})$, $k \in \{s_0, \dots, s_1\}$ be an integer, and let $B = B(x,2^{-k})$. Let $\e>0$ be small enough so that $\e < 2^{-s_1}$. By Lemma 3.1, we have that
		
		\[\beta_{2,E'}^d(x,2^{-k})^2 \lesssim \beta_{2,F}^d(x,2^{1-k})^2 + \frac{1}{r_B^d}\int_{z\in E' \cap 2B}\left(\frac{\dist(z,F)}{r_B}\right)^2d\hm^d(z).\]
		By definition, we must have that $\dist(z,F)\leq \e$ for any $z\in E'\subseteq E\cap F_\e$, and so 
		
		\[\frac{1}{r_{B}^d}\int_{z\in E' \cap 2B}\left(\frac{\dist(z,F)}{r_{B}}\right)^2d\hm^d(z) \leq \frac{\e^2}{r_{B}^{d+2}}\hm^d(E' \cap 2B) \sim 2^d\frac{\e^2}{r_{B}^2}.\]
		Thus, after summing over scales $s_0 \leq k \leq s_1$, we have that 
		
		\[\eta M -2^d\e^2\cdot\frac{1}{3}(4^{s_1+1} - 4^{s_0}) \lesssim \sum_{k=s_0}^{s_1}\beta_{2,F}^d(x,2^{1-k})^2.\]
		Since $x\in E'\cap X_E({2^{-s_0}})$, it follows that if $y\in F\cap B(x,2^{-k})$, then $B(y,2^{2-k}) \supseteq B(x,2^{1-k})$.
		Using the monotonicity of $\beta$-numbers, it follows that
		\[\beta_{2,F}^d(x, 2^{1-k})^2 \leq 2^{d+2}\beta_{2,F}^d(y, 2^{2-k})^2.\]
		Hence, 
		\[\eta M -2^d\e^2\cdot\frac{1}{3}(4^{s_1+1} - 4^{s_0}) \lesssim 2^{d+2}\sum_{k=s_0}^{s_1}\beta_{2,F}^d(y, 2^{2-k})^2.\]
		Let $y_j$, $j=1, \dots, \ell$, denote the centers of balls in the cover $\{B_j\}$ of $E$ which are in $E'$.
		Let $\Psi_j:E'\cap B_j \rightarrow F\cap 2B_j$ be any map, and let $B_j^* \coloneq B(\Psi_j(y_j),2^{-s_0})$.  
		Integrating over $F\cap 2B_j^*$, we get that
		\[(2\cdot2^{-s_0})^d\left(\eta M -2^d\e^2\cdot\frac{1}{3}(4^{s_1+1} - 4^{s_0})\right) \lesssim 2^{d+2}\int_{y\in F\cap 2B_j^*}\sum_{k=s_0}^{s_1}\beta_{2,F}^d(y, 2^{2-k})^2d\hm^d(y),\]
		for which the term $(2\cdot 2^{-s_0})^d \sim \hm^d(F \cap 2B_j^*)$ due to the Ahlfors-regularity of $F$. 
		Summing over $j = 1, \dots, \ell$ for which $\ell \coloneq |X_E(2^{-s_0})\cap E'|$, 
		
		\begin{align}\label{3.3}
			\tag{3.3}
			\ell(2\cdot2^{-s_0})^d\left(\eta M -2^d\e^2\cdot\frac{1}{3}(4^{s_1+1} - 4^{s_0})\right) \lesssim& 2^{d+2}\sum_{j=1}^\ell \int_{y\in F\cap 2B_j^*}\sum_{k=s_0}^{s_1}\beta_{2,F}^d(y, 2^{2-k})^2d\hm^d(y) \\
			\lesssim& 2^{d+2}\sum_{j=1}^\ell \int_{y\in F\cap 2B_j^*}J_{2,F}(y)d\hm^d(y). \nonumber
		\end{align}
		By assumption, we have that
		\begin{equation}\label{3.4}
			\tag{3.4}
			\alpha|X_E(2^{-s_0})| < \ell \lesssim \left(\frac{\diam(E\cap F_\e)}{2^{-s_0}}\right)^d \lesssim \frac{d^{d/2}L^d}{2^{-s_0d}},
		\end{equation}
		and since $F$ is uniformly rectifiable, we have that 
		\begin{equation}\label{3.5}
			\tag{3.5}
			\int_{y\in F\cap 2B_j^*}J_{2,F}(y)d\hm^d(y) \lesssim (2\cdot 2^{-s_0})^d,
		\end{equation}
		and so combining inequalities (\ref{3.3}), (\ref{3.4}), and (\ref{3.5}) one has that 
		\[\alpha|X_E(2^{-s_0})|2^{-s_0d}\left(\eta M -2^d\e^2\cdot\frac{1}{3}(4^{s_1+1} - 4^{s_0})\right) \lesssim 2^{2d+2}d^{d /2}L^d,\]
		and since $|X_E(2^{-s_0})|2^{-s_0d} \geq \hm^d_{2^{-s_0}}(E)$, we get the desired result. 
	\end{proof}
	
	\begin{proof}[Proof of Theorem 1.2]		
		Let $B^1_k = B(x_E,2^{-k})$ be a ball centered on $E'\subseteq E\cap F_\e$, $B^2_k = B(y,2^{-k})$ a ball centered on $F$ of equal radius with $x_E\in E'\cap B^2_k$, so that $B^1_k \subseteq 2B^2_k$. By Lemma 2.21 of \cite{AS19} (with $p=2$) together with the fact that $F$ is Ahlfors-regular and hence $\beta_{2,F}^d\sim \check{\beta}_{2,F}^d$, we have that for some $d$-plane $P$, 
		\[\check{\beta}_{2,E'}^d(B^1_k,P) \lesssim_{c,d} \beta_{2,F}^d(2B^2_k,P) + \left(\frac{1}{r_{B^1_k}^d}\int_{E'\cap2B^1_k}\left(\frac{\dist(y,F)}{r_{B^1_k}}\right)^2d\hc^d(y)\right)^{1/2}.\]
		By monotonicity of the Choquet integral and the trivial inequality $\hc^d(A)\leq (\diam A)^d$, we have that
		\begin{align*}
			\check{\beta}_{2,E'}^d(B^1_k,P) \lesssim& \beta_{2,F}^d(2B^2_k,P) + \left(\frac{1}{r_{B^1_k}^{d+2}}\e^2\hc^d(E'\cap2B^1_k)\right)^{1/2} \\
			\leq& \beta_{2,F}^d(2B^2_k,P) + \left(\frac{1}{r_{B^1_k}^{d+2}}\e^2\cdot (4r_{B^1_k})^d\right)^{1/2} \\
			=& \beta_{2,F}^d(2B^2_k,P) + \frac{2^d\e}{r_{B^1_k}}.
		\end{align*}
		Taking the infimum over $d$-planes, we have that 
		\[\check{\beta}_{2,E'}^d(B^1_k) \lesssim \beta_{2,F}^d(2B^2_k) + \frac{2^d\e}{r_{B^1_k}},\]
		and after squaring both sides we have that
		\[\check{\beta}_{2,E'}^d(x_E,2^{-k})^2 \lesssim \beta_{2,F}^d(y,2^{1-k})^2 + 4^{d}\e^2\cdot2^{2k}.\]
		So, if $y'\in X_F(2^{-s_0})$, then using monotonicity we have that 
		\[\cbetasqSetCenterRadius{E'}{x_E}{2^{-k}} \lesssim \frac{A_F}{2^{-s_0d}}\int_{F\cap B(y',2^{-s_0})}\betasqSetCenterRadius{F}{y}{2^{1-k}}d\hm^d(y) + 4^d\e^22^{2k}.\]
		After summing over $k = s_0,\dots,s_1$, we have that 
		\begin{align*}
			M \leq \mathscr{J}_{2,E'}^{s_0,s_1}(x_E) \lesssim& \frac{A_F}{2^{-s_0d}}\int_{F\cap B(y',2^{-s_0})}\sum_{k=s_0}^{s_1}\betasqSetCenterRadius{F}{y}{2^{1-k}}d\hm^d(y) +  \sum_{k=s_0}^{s_1}4^d\e^22^{2k} \\
			\lesssim&	\frac{A_F}{2^{-s_0d}}\int_{F\cap B(y',2^{-s_0})}J_{2,F}(y)d\hm^d(y) +  \frac{4^d}{3}\e^2\left(4^{s_1+1}-4^{s_0}\right). \\
		\end{align*}
		Since $F$ is uniformly rectifiable, we have that
		\[\frac{A_F}{2^{-s_0d}}\int_{F\cap B(y',2^{-s_0})}J_{2,F}(y)d\hm^d(y) \leq A_FC_F,\]
		for which $C_F$ is the uniform rectifiability constant for $F$. 
		Thus we have that 
		\begin{equation}\label{3.6}
			\tag{3.6}
			M - \frac{4^d}{3}\e^2\left(4^{s_1+1}-4^{s_0}\right) \lesssim A_FC_F,
		\end{equation}
		thus obtaining (\ref{1.2}). 
	\end{proof}
	
	\begin{proof}[Proof of Theorem 1.3]
		We follow the proof of Theorem 1.2, but with $x_E$ replaced by any point $x\in E'$, and also with $M$ replaced by $\eta M$, and so we would obtain
		\begin{equation}\label{3.7}
			\tag{3.7}
			\eta M - \frac{4^d}{3}\e^2\left(4^{s_1+1}-4^{s_0}\right) \lesssim A_FC_F.
		\end{equation}
		The inequality (\ref{3.7}) gives an estimate that comes from a single point $x\in E'$ and $y'\in F$.
		From here we sum this inequality over points in $X_F(2^{-s_0})$ and count the multiplicity to balance out the difference in the Assouad dimension of the sets $E$ and $F$. 
		Note that given any $y'\in X_F(2^{-s_0})$, there are at most, up to the doubling constant of $E'$, $2^A$ points of $X_E(2^{-s_0})\cap E'$ inside the ball $B(y',2^{-s_0})$, or in other words, 
		\[|X_F(2^{-s_0})| \gtrsim 2^{-A}|X_E(2^{-s_0})\cap E'| \geq \frac{\alpha}{2^{A}}|X_E(2^{-s_0})|.\]
		However, since $F$ is $d$-Ahlfors regular, it follows that 
		\[|X_F(2^{-s_0})| \sim \left( \frac{\diam(F)}{2^{-s_0}}\right)^d.\]
		Thus, after summing over all $y'\in X_{F}(2^{-s_0})$ in (\ref{3.7}), we have that 
		\[ \frac{\alpha}{2^A}|X_{E}(2^{-s_0})|\left(\eta M - \frac{4^d}{3}\e^2\left(4^{s_1+1}-4^{s_0}\right)\right)\lesssim \left( \frac{\diam(F)}{2^{-s_0}}\right)^d,\]
		and hence 
		\[ \frac{\alpha}{2^A}\hm_{2^{-s_0}}^d(E)\left(\eta M - \frac{4^d}{3}\e^2\left(4^{s_1+1}-4^{s_0}\right)\right)\lesssim (\diam(F))^d,\]
		obtaining (\ref{1.3}), and thus proving the theorem. 		
	\end{proof}
	
	\begin{proof}[Proof of Theorem 1.4]
		Given $x\in E'\subseteq E^{\e,F}$ and $s_0(x) \leq k \leq s_1(x)$, let $B = B(x,2^{-k})$. Then, using (\ref{3.1}) one obtains
		\[\beta_{2,E'}^d(x,2^{-k})^2 \lesssim \beta_{2,F}^d(x,2^{1-k})^2 + \frac{1}{r_B^d}\int_{z\in E' \cap 2B}\left(\frac{\dist(z,F)}{r_B}\right)^2d\hm^d(z).\]
		For $z\in E'$ we have that $\dist(z,F) \leq \e(z)$, and since $\e^2$ satisfies the $A_1$ condition, it follows that 
		\[\frac{1}{r_B^d}\int_{z\in E' \cap 2B}\left(\frac{\dist(z,F)}{r_B}\right)^2d\hm^d(z) \leq \frac{2^d}{r_B^2}\cdot\frac{1}{(2r_B)^d}\int_{z\in E' \cap 2B(x,r_B)} \e(z)^2\hm^d(z) \lesssim 2^d\cdot\frac{\e(x)^2}{r_B^2},\]
		for which the last inequality uses the $A_1$ condition and monotonicity, as $E'\subseteq E$. 
		Thus, after summing over $k$ we have that
		\begin{equation}\label{3.10}
			\tag{3.10}
			\eta M - 2^d\e^2(x)\cdot\frac{1}{3}\left(4^{s_1(x)+1}-4^{s_0(x)}\right) \lesssim \sum_{k=s_0(x)}^{s_1(x)}\beta_{2,F}^d(x,2^{1-k})^2 \leq \sum_{k=s_0^*}^{s_1^*}\beta_{2,F}^d(x,2^{1-k})^2,
		\end{equation}
		for which $s_1^* = \sup_{x\in E'}s_1(x)$ and $s_0^* = \inf_{x\in E'}s_0(x)$. 
		
		The goal is to integrate (\ref{3.10}) over all $x\in E'$, transfer points from $E'$ to $F$, and then obtain an estimate on the right-hand side by invoking the geometric lemma. We will now perform the mass transfer step locally on balls in a cover of $E'$. 
		
		Cover $E'$ by balls $\{B_j\}_{j=1}^\ell$ centered on $E'$ of constant radius $r=2^{-s_0}$ such that the balls $\frac{1}{5}B_j$ form a disjoint collection. Here we have that $r$ is large enough so that $F\cap B_j \neq \emptyset$. 
		
		Let $B_j = B(x_j,r)$, and let $\DD_{E' \cap B_j, m}$ denote a separated net consisting of $2^{md}$ points (up to the Ahlfors-regularity constant) in $E' \cap B_j$ which is a subset of a maximally $\diam(E' \cap B)2^{-m}$-separated net. 
		
		Let $N_0, N_1$ be chosen large enough so that for any $m\geq N_0$ and $l \geq N_1$, 
		\begin{align*}
			\frac{1}{r^d}\int_{E' \cap B_j}\beta_{2,F}^d(\cdot,2^{1-k})^2 \sim& 2^{-md}\sum_{y\in \DD_{E' \cap B_j, m}}\beta_{2,F}^d(y,2^{1-k})^2, \\
			\frac{1}{(2r)^d}\int_{F \cap 2B_j}\beta_{2,F}^d(\cdot,2^{3-k})^2 \sim& 2^{-ld}\sum_{y\in \DD_{F \cap 2B_j, l}}\beta_{2,F}^d(y,2^{3-k})^2.
		\end{align*}
		Write
		\[\DD_{E' \cap B, N_0} = \{x_1, x_2, \dots\},\]
		for which
		\[\dist(x_i, F) \leq \dist(x_{i+1}, F).\]
		We also assume that $N_1$ is large enough so that $\dist(x_1,F) > 2^{-N_1}$, and we let $N = \max\{N_0,N_1\}$.
		
		We define the mappings $\varphi_j:\DD_{E' \cap B_j, N_0} \rightarrow \mathcal{P}(\DD_{F\cap 2B_j,N})$, as follows.
		Let 
		\[\Phi_i = \{y\in\DD_{F\cap 2B_j,N}: d(y,x_i) < 2\dist(x_i, F)\}, \]
		which is nonempty. Let $\varphi_j(x_1)$ be the uniform probability measure on $\Phi_1$. 
		Given $\varphi_j(x_1), \dots, \varphi_j(x_{\kappa-1})$, we define $\varphi_j(x_\kappa)$ as the probability measure on $\Phi_\kappa$, so that the measure 
		\(\sum_{i\leq \kappa}\varphi_j(x_i)\vert_{\Phi_\kappa}\)
		approximates $\kappa$ times the uniform distribution on $\Phi_\kappa$ (as in the construction of Lemma 3.1). 
		As before, we have that for any $y\in \DD_{F\cap 2B_j,N}$, 
		\[2^{-N_0d}\sum_{x\in\DD_{E' \cap B_j, N_0}}\varphi_j(x)\{y\} \leq C2^{-Nd}.\]
		
		Given $B_{j} = B(x_j, r)$, consider $\Psi_{j,k}:\DD_{E' \cap B_{j}, N_0}\rightarrow \DD_{F\cap 2B_{j}, N}$ such that given $\xi\in \DD_{E'\cap B_j}$, $\Psi_{j,k}(\xi)\in \spt\varphi_j(\xi)$ so that $\Psi_{j,k}(\xi)$ minimizes $\beta_{2,F}^d(\cdot, 2^{3-k})^2$ in $\spt\varphi_{j}(\xi)$. Then, 
		\begin{align}\label{3.11}
			\beta_{2,F}^d(\Psi_{j,k}(\xi), 2^{3-k})^2 \leq& \sum_{y\in \text{spt}\varphi_{j}(\xi)}\varphi_{j}(\xi)\{y\}\beta_{2,F}^d(y,2^{3-k})^2 \nonumber \\
			\tag{3.11} \sum_{\xi\in \DD_{E'\cap B_{j},N_0}}\beta_{2,F}^d(\Psi_{j,k}(\xi), 2^{3-k})^2 \leq& C2^{(N_0-N)d}\sum_{y\in \DD_{F\cap 2B_{j}, N}}\beta_{2,F}^d(y,2^{3-k})^2.
		\end{align}
		
		We now integrate inequality (\ref{3.10}) over $x\in E'$ to obtain 
		
		\begin{equation}\label{3.12}
			\tag{3.12}
			\int_{E'}\eta M - 2^d\e^2(x)\cdot\frac{1}{3}\left(4^{s_1(x)+1}-4^{s_0(x)}\right)d\hm^d(x) \lesssim \sum_{k=s_0^*}^{s_1^*}\int_{E'}\beta_{2,F}^d(x,2^{1-k})^2d\hm^d(x).
		\end{equation}
		
		Since $\{B_j\}_{j=1}^\ell$ forms a cover for $E'$, it follows that
		\begin{align*}
			\int_{E'}\beta_{2,F}^d(x,2^{1-k})^2d\hm^d(x) \leq& \sum_{j=1}^\ell\int_{E'\cap B_j}\beta_{2,F}^d(x,2^{1-k})^2d\hm^d(x) \\
			\sim& \sum_{j=1}^\ell \frac{r^d}{2^{N_0d}}\sum_{\xi \in \DD_{E' \cap B_j, N_0}}\beta_{2,F}^d(\xi,2^{1-k})^2.
		\end{align*}
		
		By the definition of $\Psi_{j,k}$, we can see that $B(\Psi_{j,k}(\xi), 2^{3-k})\supseteq B(\xi,2^{1-k})$, and so by the monotonicity of $\beta$-numbers one sees that
		\[\beta_{2,F}^d(\xi,2^{1-k})^2 \leq 4^{d+2}\beta_{2,F}^d(\Psi_{j,k}(\xi), 2^{3-k})^2,\]
		hence by (\ref{3.11}) we have that
		\begin{align}\label{3.13}
			\int_{E'}\beta_{2,F}^d(x,2^{1-k})^2d\hm^d(x) \leq& 4^{d+2}r^d\sum_{j=1}^\ell 2^{-N_0d}\sum_{\xi \in \DD_{E' \cap B_j, N_0}} \beta_{2,F}^d(\Psi_{j,k}(\xi), 2^{3-k})^2. \nonumber \\
			\lesssim& 4^{d+2}r^d\sum_{j=1}^\ell 2^{-Nd}\sum_{y\in \DD_{F\cap 2B_{j}, N}}\beta_{2,F}^d(y,2^{3-k})^2 \nonumber\\
			\sim& 4^{d+2}r^d\sum_{j=1}^\ell \frac{1}{(2r)^d}\int_{F \cap 2B_j}\beta_{2,F}^d(y,2^{3-k})^2 d\hm^d(y) \nonumber\\
			\tag{3.13} =& 2^{d+4}\sum_{j=1}^\ell\int_{F \cap 2B_j}\beta_{2,F}^d(y,2^{3-k})^2 d\hm^d(y).
		\end{align}
		
		Combining (\ref{3.12}) and (\ref{3.13}), we obtain the following inequality
		
		\begin{equation}\label{3.14}
			\tag{3.14}
			\int_{E'}\eta M -\e^2(x)\cdot\frac{2^d}{3}\left(4^{s_1(x)+1}-4^{s_0(x)}\right)d\hm^d(x) \lesssim 2^{d+4} \sum_{k=s_0^*}^{s_1^*}\sum_{j=1}^\ell\int_{F \cap 2B_j}\beta_{2,F}^d(y,2^{3-k})^2 d\hm^d(y)	
		\end{equation}
		
		We now recenter the balls $B_j$ to be centered on $F$. Given $x_j$, choose any points $y_j\in F\cap B_j$, which exists because we assume that $r$ is large enough. Then, it follows by triangle inequality that $F\cap 2B(x_j,r) \subseteq F\cap 3B(y_j,r)$, and so by (\ref{3.14}) we have that
		
		\begin{align}\label{3.15}
			\int_{E'}\eta M -\e^2(x)\cdot\frac{2^d}{3}\left(4^{s_1(x)+1}-4^{s_0(x)}\right)d\hm^d(x) \lesssim& 2^{d+4} \sum_{k=s_0^*}^{s_1^*}\sum_{j=1}^\ell\int_{F \cap 3B(y_j,r)}\beta_{2,F}^d(y,2^{3-k})^2 d\hm^d(y) \nonumber \\
			\lesssim& 2^{d+4} \sum_{j=1}^\ell\int_{F \cap 3B(y_j,r)}J_{2,F}(y) d\hm^d(y) \nonumber \\
			\tag{3.15} \lesssim& 2^{d+4} \sum_{j=1}^\ell(3r)^d = 2^{d+4}\cdot\ell\cdot(3r)^d,
		\end{align}
		
		for which the last inequality follows from the uniform rectifiability of $F$. 
		
		Recall that $\ell$ is the total number of balls $\{B_j\}$, and that the balls form a cover of $E'$ for which $\{\frac{1}{5}B_j\}$ are disjoint. Thus, we can bound $\ell$ from above

		\[\ell\cdot(3r)^d \lesssim \left(\frac{\diam(E^{\e,F})}{5^{-1}r}\right)^d\cdot (3r)^d \lesssim 15^d\cdot d^{d/2}L^d,\]
		and so one obtains that 
		
		\[\int_{E'}\eta M -\e^2(x)\cdot\frac{2^d}{3}\left(4^{s_1(x)+1}-4^{s_0(x)}\right)d\hm^d(x) \lesssim_{E,F,d} L^d.\]
		
	\end{proof}
	
	\begin{proof}[Proof of Theorem 1.5]
		Suppose that we are given a measure $\mu$ such that $J_{\alpha,\mu}^{r,R}(x) \geq M$ for all $x\in \RR^n$. Let $\nu$ be a uniformly $d$-rectifiable measure. If $B = B(x,t)$ is any open ball, then by Corollary 2.6.1 it follows that	
		\[\alpha_\mu^d(x,t)^2 \lesssim \alpha_\nu^d(x,t)^2 + \left(\frac{F_B(\widetilde{\mu},\widetilde{\nu})}{t}\right)^2.\]
		After dividing both sides by $t$ and integrating from $r\leq t\leq R$, we have that 
		\begin{align*}
			M \leq J_{\alpha,\mu}^{r,R}(x) \lesssim& \int_r^R\alpha_\nu^d(x,t)^2\frac{dt}{t} + \e^2\int_r^R \frac{dt}{t^3} \\
			=& \int_r^R\alpha_\nu^d(x,t)^2\frac{dt}{t} + \frac{\e^2}{2}\left( \frac{1}{r^2} - \frac{1}{R^2}\right),
		\end{align*}
		and hence
		\begin{equation*}
			M - \frac{\e^2}{2}\left( \frac{1}{r^2} - \frac{1}{R^2}\right) \lesssim \int_r^R\alpha_\nu^d(x,t)^2\frac{dt}{t}.
		\end{equation*}
		Thus, applying Lemma 2.7, we have that 
		\begin{align*}
			M - \frac{\e^2}{2}\left( \frac{1}{r^2} - \frac{1}{R^2}\right) \lesssim& \frac{1}{\nu(B(y,R))}\int_{B(y,R)}\int_r^R\alpha_\nu^d(x,t)^2\frac{dt}{t}d\nu(x). \\
			\leq& A_\nu C_\nu.
		\end{align*}
	\end{proof}
	
	\section{Appendix}
	In this section we show that the Carleson constant for a bi-Lipschitz image is at most $L^{3d+4}$, for which $L$ is the Lipschitz constant. 
	
	Due to Rademacher's Theorem, every Lipschitz function is differentiable almost everywhere, and so in particular every Lipschitz function is well approximated by an affine function at very small scales. A quantitative version of this statement is given by Dorronsoro, see \cite{Dor85}. We will state a simpler and dyadic version for Lipschitz maps, but first we will define the quantity $\gamma_{2,f}$ (sometimes referred to as $\Omega_f$): 
	given a bounded Borel set $Q\subseteq\RR^d$ and $f:\RR^d\rightarrow \RR$, we set 
	\[\gamma_{2,f}(Q)\coloneq \inf\left\{\int_Q \left( \frac{|f(y)-A(y)|}{\diam(Q)}\right)^2\frac{dy}{|Q|}\right\}^{1 /2},\]
	for which the infimum is taken over all affine functions $A$. Here we use the notation $|Q| = \hm^d(Q)$, and one can also define an analogous quantity for vector-valued functions: given a bounded Borel set $Q\subseteq\RR^d$ and $f:\RR^d\rightarrow\RR^n$, we set 
	\[\gamma_{2,f}(Q)\coloneq \inf\left\{\int_Q \left( \frac{||f(y)-A(y)||_{\RR^n}}{\diam(Q)}\right)^2\frac{dy}{|Q|}\right\}^{1 /2},\]
	for which the infimum is taken over all affine mappings $A$. 
	We see that if $f(x) = (f_1(x),\dots,f_n(x))$ and $A(x) = (A_1(x),\dots,A_n(x))$, we have that 
	\[\gamma_{2,f}(Q)^2 = \inf\int_Q \left( \frac{||f(y)-A(y)||_{\RR^n}}{\diam(Q)}\right)^2\frac{dy}{|Q|} = \sum_{j=1}^n\inf\int_Q \left( \frac{|f_j(y)-A_j(y)|}{\diam(Q)}\right)^2\frac{dy}{|Q|} = \sum_{j=1}^n\gamma_{2,f_j}(Q)^2.\]	
	These $\gamma$-numbers quantify how well a function (or mapping) $f$ is approximated by an affine function (or map). They satisfy a Carleson packing condition similar to that of $\beta$-numbers and $\alpha$-numbers, which is given by Dorronsoro's Theorem. Here we provide a simple version, which is all we will need in this paper. 
	\begin{proposition}[Dorronsoro's Theorem for Lipschitz maps]
		Suppose $f:\RR^d\rightarrow \RR^n$ is $L$-Lipschitz. Then, given any dyadic cube $R$ and $Q\subseteq R$ being dyadic subcubes,
		\[\sum_{Q\subseteq R}\gamma_{2,f}(3Q)^2|Q| \lesssim_{d,n} L^2|R|.\]		
	\end{proposition}
	
	We will make use of a  dyadic version of the $L^2$-$\beta$ numbers: given a bounded Borel set $Q\subseteq \RR^n$, define 
	\[\beta_{2,E}^d(Q)^2 \coloneq \inf_P\int_Q\left( \frac{\dist(x,P)}{\diam Q}\right)^2\frac{d\hm^d\restr E(x)}{|E\cap Q|},\]
	for which the infimum is taken over all $d$-planes $P$ in $\RR^n$. This is the same as $\beta_2^d(\hm^d\restr E,Q)$ using the notation of $\mathsection{2.3}$. 
	
	In these dyadic formulations, we will be taking $Q$ to be dyadic cubes either in $\RR^d$, or Christ-David cubes over a $d$-Ahlfors-regular set $E\subseteq \RR^n$. Here we quote the definition from section I-3 of \cite{DS93}:
	\begin{definition}[Chirst-David Cubes]
		Given a $d$-Ahlfors regular set $E\subseteq \RR^n$, there is a family of measurable subsets $\Delta_j$, $j\in\ZZ$, of measurable subsets of $E$ satisfying 
		\begin{itemize}
			\item[(I)] Each $\Delta_j$ is a partition of $E$. 
			\item[(II)] If $Q\in \Delta_j$ and $Q'\in \Delta_k$, for some $k\geq j$, then either $Q\subseteq Q'$ or $Q\cap Q' = \emptyset$. 
			\item[(III)] For any $j\in\ZZ$ and $Q\in \Delta_j$, 
			\[ \frac{2^j}{C}\leq \diam(Q)\leq C2^j \qquad \text{and} \qquad \frac{2^{jd}}{C}\leq |Q|\leq C2^{jd}.\]
			\item[(IV)] For any $j\in\ZZ$ and $Q\in \Delta_j$, 
			\[|\{x\in Q: \dist(x,E\backslash Q)\leq \tau2^j\}| + |\{x\in E\backslash Q: \dist(x,Q)\leq \tau2^j\}| \leq C\tau^{1 /C}2^{jd},\]
			for all $0<\tau<1$. 
		\end{itemize}
		Here, $C = C(d,n,E)$ depends only on $d$, $n$, and the Ahlfors-regularity constant of $E$. 		
	\end{definition}
	Any $d$-Ahlfors regular set has such a decomposition. For a proof, see Appendix I of \cite{Dav91}. From here on out, we will refer to the Christ-David cubes as simply `dyadic cubes'. 
	
	We can now compare the dyadic $\beta$-numbers and $\gamma$-numbers. 
	
	Let $f:[0,1]^d\rightarrow \RR^n$ be a bi-Lipschitz map, and take $F = \Ima(f)$. The dyadic cubes of $F$ come from the bi-Lipschitz images of the standard dyadic cubes on $[0,1]^d$ by $f$. 
	Given any plane $P$ and any cube $Q\in \Delta_{[0,1]^d}$, we have that
	\begin{align*}
		\beta_{2,F}(f(Q))^2 \leq& \frac{1}{\hm^d(f(Q))}\int_{f(Q)}\left( \frac{\dist(x,P)}{\diam(f(Q))}\right)^2 d\hm^d(x) \\
		=& \frac{1}{\hm^d(f(Q))}\int_{Q}\left( \frac{\dist(f(y),P)}{\diam(f(Q))}\right)^2 J_df(y)d\hm^d(y) \\
		\leq& L^{2d+2}\int_{Q}\left( \frac{\dist(f(y),P)}{\diam(Q)}\right)^2 d\hm^d(y).
	\end{align*}
	
	Now, if $P$ is the image of an affine function $A$,then it follows that for any $y$, $\dist(f(y),P)\leq |f(y)-A(y)|$, and so
	\[\beta_{2,F}(f(Q))^2\leq L^{2d+2}\int_{Q}\left( \frac{|f(y)-A(y)|}{\diam(Q)}\right)^2 d\hm^d(y),\]
	and so taking the infimum over affine functions $A$, we have that 
	\begin{equation}\label{4.1}
		\tag{4.1}
		\beta_{2,F}(f(Q))^2\leq L^{2d+2}\gamma_{2,f}(Q)^2.
	\end{equation}
	
	Now, one can see that if $\Delta_F$ forms dyadic cubes over $F$, then the geometric lemma is equivalent to the following dyadic version: if $R\in \Delta_F$ and $Q\subseteq R$ are dyadic subcubes of $R$, then
	\[\sum_{Q\subseteq R} \beta_{2,F}(3Q)^2|Q| \leq C_F|R|.\]
	So, if $Q,R$ are dyadic cubes in $[0,1]^d$ and $Q_F,R_F\in\Delta_F$, then
	\begin{align*}
		\sum_{Q_F\subseteq R_F} \beta_{2,F}(3Q_F)^2|Q_F| =& \sum_{Q\subseteq R} \beta_{2,F}(3f(Q))^2|f(Q)| \\
		\leq& L^{3d+2}\sum_{Q\subseteq R} \gamma_{2,E}(3Q)^2|Q| \\
		\lesssim_{d,n}& L^{3d+4}|R|,
	\end{align*}
	for which the last inequality follows from Dorronsoro's Theorem. 
	Since the Carleson constant $C_F$ is the infimal constant $C$ for which the packing condition 
	\[\sum_{Q\subseteq R} \beta_{2,F}(3Q)^2|Q| \leq C|R|\]
	holds, it follows that if $F$ is a bi-Lipschitz image of a cube, then, 
	\[C_F\lesssim_{d,n} L^{3d+4}.\]

	\printbibliography

@book{Mat95, title={Geometry of Sets and Measures in Euclidean Spaces}, author={Mattila, P.}, year={1995}, publisher = {Cambridge University Press}}

@book{Mat22, address={Cambridge}, series={London Mathematical Society Lecture Note Series}, title={Rectifiability: A Survey}, ISBN={978-1-009-28808-8}, DOI={10.1017/9781009288057},  publisher={Cambridge University Press}, author={Mattila, P.}, year={2022}, collection={London Mathematical Society Lecture Note Series}}

@book {DS93,
	AUTHOR = {David, G. and Semmes, S.},
	TITLE = {Analysis of and on uniformly rectifiable sets},
	SERIES = {Mathematical Surveys and Monographs},
	VOLUME = {38},
	PUBLISHER = {American Mathematical Society, Providence, RI},
	YEAR = {1993},
	MRNUMBER = {1251061},
	DOI = {10.1090/surv/038},
}

@book{Dav91, address={Berlin, Heidelberg}, series={Lecture Notes in Mathematics}, title={Wavelets and Singular Integrals on Curves and Surfaces}, volume={1465}, publisher={Springer}, author={David, G.}, year={1991}, collection={Lecture Notes in Mathematics} }

@book{Duo01, 
	author = {Duoandikoetxea, J.},
	translator = {Cruz-Uribe, D.},
	title = {Fourier Analysis},
	series = {Graduate Studies in Mathematics}, 
	volume = {29},
	publisher = {American Mathematical Society, Providence, RI}, 
	year = {2001}, 
	DOI = {https://doi.org/10.1090/gsm/029}
}

@book{FG23, title={An Invitation to Optimal Transport, Wasserstein Distances, and Gradient Flows}, ISBN = {978-3-98547-050-1}, DOI={10.4171/etb/25}, publisher = {EMS Press}, author={Figalli, A. and Glaudo, F.}, year={2023}, month=may}

@article{AS19, title={An Analyst’s Traveling Salesman Theorem for sets of dimension larger than one}, url={http://arxiv.org/abs/1609.02892}, DOI={10.48550/arXiv.1609.02892},number={arXiv:1609.02892}, publisher={arXiv}, author={Azzam, J. and Schul, R.}, year={2019} }

@article{Tol15, title={Characterization of $n$-rectifiability in terms of Jones’ square function: part I}, DOI={10.1007/s00526-015-0917-z}, number={54}, journal = {Calc. Var.}, author={Tolsa, X.}, year={2015} }

@article{AT15, title={Characterization of $n$-rectifiability in terms of Jones’ square function: Part II}, DOI={10.1007/s00039-015-0334-7}, number={25}, journal={Geometric and Functional Analysis}, author={Azzam, J. and Tolsa, X.}, year={2015}}

@article{Sch06, title={Ahlfors-Regular Curves In Metric Spaces}, url={http://arxiv.org/abs/math/0605454}, DOI={10.48550/arXiv.math/0605454}, author={Schul, R.}, year={2006}}

@article{ENV25, title={Quantitative Reifenberg theorem for measures}, volume={310}, ISSN={0025-5874, 1432-1823}, url={https://link.springer.com/10.1007/s00209-025-03743-5}, DOI={10.1007/s00209-025-03743-5}, number={3}, journal={Mathematische Zeitschrift}, author={Edelen, N. and Naber, A. and Valtorta, D.}, year={2025}}

@book{DS91,
	author = {David, G. and Semmes, S.},
	title = {Singular integrals and rectifiable sets in $\mathbb{R}^n$. {Au-del\`a} des graphes lipschitziens},
	series = {Ast\'erisque},
	year = {1991},
	publisher = {Soci\'et\'e math\'ematique de France},
	number = {193},
	mrnumber = {1113517},
	zbl = {0743.49018},
	language = {en},
	url = {https://www.numdam.org/item/AST_1991__193__1_0/}
}

@article{GMcC21, title={Wild examples of countably rectifiable sets}, volume={46}, ISSN={27370690, 2737114X}, url={https://afm.journal.fi/article/view/109631}, DOI={10.5186/aasfm.2021.4632}, number={1}, journal={Annales Fennici Mathematici}, author={Goering, M. and McCurdy, S.}, year={2021}}

@article{Jon90, title={Rectifiable sets and the Traveling Salesman Problem.}, volume={102}, ISSN={0020-9910; 1432-1297/e}, url={https://eudml.org/doc/143825}, number={1}, journal={Inventiones mathematicae}, author={Jones, P. W.}, year={1990}, pages={1–16}}

@article{ATT18, title={Characterization of rectifiable measures in terms of $\alpha$-numbers}, url={http://arxiv.org/abs/1808.07661}, DOI={10.48550/arXiv.1808.07661}, number={arXiv:1808.07661}, publisher={arXiv}, author={Azzam, J. and Tolsa, X. and Toro, T.}, year={2018}, month=aug}

@article{Tol19, title={Rectifiability of Measures and the $\beta_p$ Coefficients}, volume={63}, ISSN={0214-1493, 2014-4350}, url={https://projecteuclid.org/journals/publicacions-matematiques/volume-63/issue-2/Rectifiability-of-Measures-and-the-beta_p-Coefficients/10.5565/PUBLMAT6321904.full}, DOI={10.5565/PUBLMAT6321904}, number={2}, journal={Publicacions Matemàtiques}, author={Tolsa, X.}, year={2019}, month=jan, pages={491–519}}

@article{Tol09, title={Uniform rectifiability, Calderón–Zygmund operators with odd kernel, and quasiorthogonality}, volume={98}, ISSN={1460-244X}, url={https://onlinelibrary.wiley.com/doi/abs/10.1112/plms/pdn035}, DOI={10.1112/plms/pdn035}, number={2}, journal={Proceedings of the London Mathematical Society}, author={Tolsa, X.}, year={2009}, pages={393–426}}

@article{Dor85, title={A Characterization of Potential Spaces}, volume={95}, number={1}, journal={Proceedings of the American Mathematical Society}, author={Dorronsoro, J. R.}, year={1985}, month=sep, pages={21-31}}
	
\end{document}